\documentclass[12pt]{amsart}
\usepackage{amsfonts,amssymb,eucal}

\usepackage{amsthm}
 \usepackage{amsmath}
 \usepackage{latexsym}
\usepackage{bbold,mathbbol,bbm}
\usepackage{color}

\definecolor{orange}{RGB}{255,127,0}

\definecolor{blue}{RGB}{17,84,156}

\numberwithin{equation}{section}

\newcommand{\e}{{\mbox{\rm e}}}

\newcommand{\mb}[1]{{\mbox{\boldmath{$#1$}}}}
\newcommand{\mc}[1]{{\mathcal{#1}}}
\newcommand{\got}[1]{{\mathfrak{#1}}}
\newcommand{\db}[1]{{\mathbb{#1}}}
\newcommand{\pa}{\partial}

\newcommand{\R}{\ensuremath{\mathbb{R}}}\newcommand{\C}{\ensuremath{\mathbb{C}}}
 \newcommand{\N}{\ensuremath{\mathbb{N}}}

\newcommand{\UU}{\ensuremath{\mathbb{0}}}
\newcommand{\UUN}{\ensuremath{\mathbb{0}_n}}
\newcommand{\SPn}{\ensuremath{{\mbox{\rm{Sp}}(n+1,\R)}}}
\newtheorem{Remark}{Remark}

\newtheorem{Proposition}{Proposition}
\newtheorem{lemma}{Lemma}

\newtheorem{Comment}{Comment}
\theoremstyle{definition}
\def\ii{\operatorname{i}}
\newcommand{\Ka}{K\"ahler}
\newcommand{\mr}[1]{{\mathrm{#1}}}
\newcommand{\dd}{\operatorname{d}}

\newcommand{\un}{\ensuremath{\mathbb{1}_n}}

\renewcommand{\Re}{\operatorname{Re}}
\renewcommand{\Im}{\operatorname{Im}}
\newcommand{\tr}{\operatorname{tr}}
\allowdisplaybreaks
\newcommand{\Sp}{\ensuremath{{\mbox{\rm{Sp}}(n,\R)}}}
\begin{document}
\title[Berry phases on  homogeneous spaces ]{Berry phases on  homogeneous spaces \\ attached to Siegel-Jacobi groups}
\enlargethispage{1cm}
\author{Elena Mirela Babalic, Stefan  Berceanu}
\address{''Horia Hulubei'' National
 Institute for Physics and Nuclear Engineering\\
Department of Theoretical Physics\\
PO BOX MG-6, Bucharest-Magurele, Romania}
 \email{mbabalic@theory.nipne.ro, Berceanu@theory.nipne.ro}
\begin{abstract}
We analyze the following spaces: the Siegel-Jacobi ball $\mc{D}^{J}_{n}$,  the Siegel-Jacobi  upper half-space $\mc{X}^J_{n}$  and the extended Siegel-Jacobi  upper half-space $\tilde{\mc{X}}^{J}_{n}$. The Berry connections and phases on the first two homogeneous spaces are computed in different coordinates.
\end{abstract}
\maketitle
\tableofcontents
\newpage

\section{Introduction}

The complex  Jacobi group \cite{bs,ez} of degree $n$ is defined as the
semi-direct product $G^J_n=\mr{H}_n\rtimes\text{Sp}(n,\R)_{\C}$,
where $\mr{H}_n$ denotes the $(2n+1)$-dimensional Heisenberg group \cite{sbj,nou,Y02}.
The homogeneous manifold attached to the Jacobi group $G^J_n $ is the Siegel-Jacobi  ball  $\mc{D}^J_n$ \cite{sbj}, whose points lie in
$\C^n\times\mc{D}_n$, i.e. a partially-bounded space \cite{Y08,Y10}, where  $\mc{D}_n$ denotes the
Siegel (open)  ball  of degree $n$
\[
  \mc{D}_n:=\{W\in  MS (n, \C ): \un-W\bar{W}>0\}.
  \]
  The non-compact Hermitian symmetric space
$ \operatorname{Sp}(n, \R )_{\C}/\operatorname{U}(n)$ admits the Siegel matrix realization
as a homogeneous bounded domain \cite{helg}.
The real Jacobi group of degree $n$ is defined as $G^J_n(\R):={\rm Sp}(n,\R)\ltimes \mr{H}_n$,
where $\mr{H}_n=\mr{H}_n(\R)$ is the real $(2n+1)$-dimensional Heisenberg group.
${\rm Sp}(n,\R)_{\C}$~and~$G^J_n$ are isomorphic to~${\rm Sp}(n,\R)$
and~$G^J_n(\R)$ respectively as real Lie groups, see \cite[Proposition~2]{nou}.

 We recall results concerning 
the extended Siegel-Jacobi upper half space
$\tilde{\mc{X}}^J_n\!=\!\frac{G^J_n(\R)}{\text{U}(n)}\!\approx\! \mc{X}^J_n\times \R$ introduced in \cite{SB20N}, where $\mc{X}^J_n\!\approx\!\C^n\times \mc{X}_n  $ and $\mc{X}_n\!=\!\frac{\mr{Sp}(n,\R)}{\mr{U}(n)}$,~ $\N\!\ni\! n\!>\!1$. 

The Berry phase is an important object in the study of
geometric phase physics \cite{BS,swA, GO,DP} and we studied it on homogeneous \Ka~ manifolds also in \cite{sbcag, sbl, FC, berry24}.

The paper is laid out as follows.  After a short Introduction,  in Section  \ref{PR}  we recall the \Ka~ two-form on $\mc{D}^J_n$ and its two-parameter balanced metric image on $\mc{X}^J_n$ which is obtained through  the partial Cayley transform.
Section \ref{sec:inv} recalls the invariant metric on the extended Siegel-Jacobi upper half-space and gives a remark on why we do not treat this space in the rest of the paper. Section \ref{sec:berry} contains a study of Berry connections and phases on $\mc{D}^{J}_{n}$ and $\mc{X}^{J}_{n}$, with a remark concerning $\tilde{\mc{X}}^{J}_{n}$. The paper ends with an Appendix containing three subsections: 1) Balanced metric on homogeneous 
\Ka~ manifolds, 2) Christoffel symbols, geodesic equations and 
connection matrices, and 3) Berry phases on homogeneous \Ka~ manifolds.

The present investigation gives an extended  version of the case $n=1$, treated in our paper \cite{NewBerry},
to  the case $n>1$, using \cite{SB20N}.

\textbf{Notation.}
We denote by $\mathbb{R}$, $\mathbb{C}$, $\mathbb{Z}$ and $\mathbb{N}$
 the field of real numbers, the field of complex numbers,
the ring of integers,   and the set of non-negative integers, respectively. We denote the imaginary unit
$\sqrt{-1}$ by~$\ii$, the real and imaginary parts of a complex
number $z\in\C$ by $\Re z$ and $\Im z$ respectively, and the complex
conjugate of $z$ by $\bar{z}$.
 We denote by ${\dd }$ the differential.
We use Einstein's summation convention, i.e.  repeated indices are
implicitly summed over.  The set of vector fields (respectively 1-forms) on real
manifolds  is denoted
by $\got{D}^1$ (respectively $\got{D}_1$). We denote a mixed tensor
contravariant of degree $r$ and covariant of degree $s$ by $\got{D}^r_s=\got{D}^r\times\got{D}_s$,
where $\got{D}^r=\underbrace{\got{D}^1\times \dots \times
  \got{D}^1}_{r}$ and $\got{D}_s=\underbrace{\got{D}_1\times \dots \times
  \got{D}_1}_{s}$ \cite[pages 13-17]{helg}. If $M$ is a complex manifold we
denote by $\mathcal{T}^{\,r,s}$ the tensor fields of type $(r,s)$.
  If we denote with Roman  capital letteres the Lie  groups, then their
associated Lie algebras are denoted with the corresponding lower-case
letteres. If $\got{H}$ is a Hilbert space, than we adopt the  convention  that the scalar product 
$(\cdot,\cdot)$ on
  $\got{H}\times\got{H}$ is antilinear in the first factor
$(\lambda a,b)=\bar{\lambda}(a,b),~ \lambda \in \C\setminus \{0\}
$. If $\pi$ is a representation of a Lie grup $G$
on the Hilbert $\got{H}$  and $X\in\got{g}$,  then we denote
${\bf X}:=\dd \pi (X)$  \cite{SB03,SB14,perG}. The interior  product $i_X\omega$ (interior multiplication or contraction)
of the differential form $\omega$
with $X\in\got{D}^1$ is denoted $X\lrcorner\, \omega$. We denote by
$M(n,m,\db{F})$ the set of $n\times m$ matrices with elements
in the field $\db{F}$. We sometimes use notations $\db{F}^n$ for $M(n,1,\db{F})$, and  $\db{F}^{n^2}$ for $M(n,n,\db{F})\equiv M(n,\db{F})$. If $X\in M(n,m,\db{F})$, then $X^t$ denotes the
transpose of $X$. We denote by $MS(n,\db{F}):=\{X\in M(n,\db{F})|X^t=X\}$. The
 conjugate transpose (or hermitian transpose)  of $ A\in
 M(q,\C)$  is  $A^H:=\bar{A}^t$,  also denoted by $A^{+}$.
 
\section{Preparation}\label{PR}

\noindent We follow the representation of the real Jacobi group $G^J_n(\R)$, realized as a subgroup of \SPn ~\cite{Yg93,ZIEG}, as matrices
\begin{equation}\label{ggmin1}
  g =\left(\begin{array}{cccc}a & \UU_{n1} & b& q^t\\
              \lambda & 1 & \mu &\kappa\\
              c & \UU_{n1} &  d & -p^t\\
              \UU_{1n} &  0 & \UU_{1n}&
                                        1\end{array}\right),\quad \,M=\left(\begin{array}{cccc}a&b\\c&d\end{array}\right)\in\Sp \end{equation} 
 where $\lambda,\mu,p,q \in\R^n $ (rows), $a,b,c,d\in \R^{n^2}$ and $\kappa\in\R$.
Together with $G^J_n(\R)$ consisting of elements $(M,X,\kappa)$, where $X=(\lambda,\mu)$, we consider the restricted real Jacobi  group $G^J(\R)^n_0$  of elements $(M,X)$ \cite{jac1,SB19}.
\begin{Remark}
  
a) If $ M\in \Sp$   is given by    \eqref{ggmin1}, then   the
matrices $a,b,c,d$ verify  the equivalent sets of conditions 
\begin{subequations}\label{simplecticR}
\begin{align}
{\mbox{~~}} & ab^t- ba^t = \UUN,~  ad^t-bc^t =\un, ~ cd^t-dc^t=\UUN, \label{33a}\\
 {\mbox{~~}} &a^tc-c^ta=\UUN, ~ a^td-c^tb=\un,~ b^td-d^tb=\UUN.
\end{align}
\end{subequations}
The inverse of $M$ is
 \begin{equation}\label{MINV}
  M^{-1}=\left(\begin{matrix} d^t & -b^t\\ -c^t &a^t
  \end{matrix}\right).
 \end{equation}

b) The following  subsets of  $\mr{GL}(2n,\R)$
are subgroups of \Sp
\begin{equation*}N \!=\! \left\{\!\left(\begin{array}{cc}\un & A\\ \mathbb{O}_n &
                          \un\end{array}\right): A\!=\!A^t\right\},
                  \tilde{N}=\left\{\left(\begin{array}{cc}\un
                            & \mathbb{O}_n
           \\ B & \un
                    \end{array}\right)
                      : B\!=\!B^t
                   \right\},
             \end{equation*}
          \begin{equation*}
                  D \!=\!
                      \left\{\left(\begin{array}{cc}C
                  &
                    \mathbb{O}_n\\
                 \mathbb{O}_n
 &
                (C^t)^{-1} 
      \end{array} \right): C\in\mr{GL}(n,\R)\right\}.
                                 \end{equation*}
\Sp~ is generated by $D\cup\tilde{N}\cup \{J\}$
                      and also by $D\cup{N}\cup \{J\}$.
\end{Remark}

Below $(W,z)\in  \mc{D}_n \times \C^n$,
$(v,u)\in \mc{X}_n \times \C^n$ and
the parameters $k$ and $\nu$ come from the representation theory of the Jacobi group: $k$ parametrizes the positive discrete series of ${\rm
  SU(n,n)}$, $2k\in\N$, while $\nu>0$ labels the representations of
the Heisenberg group.

\subsection{The Siegel-Jacobi ball $\mc{D}^J_n$}

Perelomov's coherent state vectors associated to  $G^J_n$
are \cite{nou,gem}     
\begin{equation}\label{csuX}
e_{z,W}= \exp ({\mb{X}})e_0\,, \quad \mb{X} := \!\sum_{i=1}^n z_i \mb{a}^{\dagger}_i +\! \sum_{i,j =1}^n w_{ij}\mb{K}^+_{ij}, \quad
 z\in \C^n,~~   W\in\mc{D}_n \,,
\end{equation} 
and the reproducing kernel $K$ is
\begin{equation}\label{KKK}
K(\bar{z},\bar{W};z,W)=K(z,W)=(e_{z,W},e_{z,W})=det (M)^\frac{k}{2}\exp F,
\end{equation}
where
\begin{subequations}
\label{MFFFF}
\begin{align}
 & M=(\un-W\bar{W})^{-1},\quad F =\frac{\nu}{2} (2F_1+F_2+F_3) \\
&F_1=z^{+}Mz, \quad F_2 =z^t \bar{W}Mz, \quad F_3=F_{2}^{+}=z^{+}M W\bar{z}.
\end{align}
\end{subequations}
Note that $M$ is Hermitean, $M^+=M=(\un-W \bar{W})^{-1}$, i.e. $M^t=\bar{M}$, since $W$ is symmetric $W=W^t$, and then $\bar{W}M=\bar{M}\bar{W}$ is symmetric.
The \Ka ~potential is
\begin{equation}\label{Kp}
  f=\log K  = \frac{k}{2}\log (\det(M))+ F.
 \end{equation}
 Using the notation
 \begin{equation}
 \label{eq:eta}
 \eta:=M(z+W\bar{z}) ~~\Longleftrightarrow ~~z=\eta-W\bar{\eta}
 \end{equation}
 and the one-forms 
\begin{equation}
\label{AB}
 A=d z+dW\bar{\eta},\quad B=M\,dW,
 \end{equation}
the \Ka~ two-form writes \cite[(3.12)]{nou} 
\begin{equation}
\label{K2f}
-\ii\omega_{\mc{D}^J_n}=
\frac{k}{2}\tr(B\wedge\bar{B})
+
\nu~{\tr}(A^t\bar{M}\wedge\bar{A}),
\end{equation}
where in the second term the trace acts on a $1\times 1$ matrix, but we keep it to treat both terms uniformly.
Explicitely, we have
\begin{equation}\label{E32bb}
 -\ii\omega_{\mc{D}^J_n}({W,z})  = \frac{k}{2}\tr\big[M\dd  W\wedge \bar{M}\dd \bar{W}\big] +\nu\tr\big[(\dd z^t+\bar{\eta}^t\dd W)\bar{M}\wedge(\dd\bar{z}+\dd \bar{W}\eta)\big].
 \end{equation}

\subsection{The Siegel--Jacobi upper half-space $\mc{X}^J_n$}

\

We use the partial Cayley transform $\Phi:\mc{X}^J_n\rightarrow \mc{D}^J_n $ and its inverse $\Phi^{-1}:\mc{D}^J_{n}\rightarrow \mc{X}^J_n$ 
 \begin{subequations}
\begin{align}
&\Phi: W \!=\!(v\!\!-\!\!\ii\un)(v\!+\!\!\ii\un)^{-1},~~z\!=\!2\ii(v\!+\! \ii \un)^{-1}\!u^t,~~v\in MS(n,\C) ,~~\Im v\!>\!0,\label{cayley1}\\
&\Phi^{-1}:v \!=\!\ii (\un\!\!-\!\!W)^{-1}(\un\!+\!W), \quad 
u^t\!=\!(\un\!\!-\!\!W)^{-1}\!z,\quad W\in \mc{D}_n,~~
\end{align}
\end{subequations}
where $u\in\C^n,v\!=\!v^t \in C^{n^2}, z\in\C^n,W\!=\!W^t\in\C^{n^{2}}$.
With the change of variables from the partial Cayley transform
$(W,z)\to (v,u)$ as in \cite[(5.3)]{nou} and writing
\begin{equation}\label{eq:real}
v=x+\ii y,~~ u=m+\ii n,~~ m=px+q,~~ n=py,~~ x,y\in MS(n,\R),~ p,q,m,n\in\R^n
\end{equation}
with $\Im v=y>0$, equations \eqref{MFFFF} become
\begin{subequations}\label{MMM}
\begin{align}
&M=\frac{1}{2\ii}(\bar{v}-\ii\un)(\bar{v}-v)^{-1}(v+\ii \un)=(\bar{v}-\ii\un)(4y)^{-1}(v+\ii\un),\\
&F_1\!=\!-2\ii\bar{u}(\bar{v}-v)^{-1}u^t=\bar{u}y^{-1}u^t,\\
&F_2 =2\!\ii u (v+\ii \un)^{-1}(\bar{v}+\ii \un)(\bar{v}-v)^{-1}u^t=-u y^{-1}u^t+2\ii u(v+\ii\un)^{-1}u^t, \\
&F_3 =2\ii \bar{u}(\bar{v}-v)^{-1}(v-\ii\un)(\bar{v}+\ii\un)^{-1}\bar{u}^t =-\bar{u}y^{-1}\bar{u}^t-2\ii \bar{u}(\bar{v}-\ii\un)^{-1}\bar{u}^t,\\
& F=\frac{\nu}{2}(2 F_1+F_2+F_3)=\nu\Big[2\, n\, y^{-1}n^t+2\Re [\,\ii\, u (v+\ii\un)^{-1}u^t]\Big].
\end{align}
\end{subequations}
Under the Cayley transform $\Phi$  \eqref{AB} writes \cite{SB21}
\begin{equation}\label{ALEFT}
A(W,z)\mapsto A((v- \ii\un)(v+ \ii\un)^{-1},2\ii u(v + \ii\un)^{-1})=
2\ii (v+\ii\un)^{-1}B^t(v,u),
\end{equation}
where $\quad B(v,u) :=\dd u - p\dd v, \quad
 p:= (u-\bar{u})(v-\bar{v})^{-1} .$

 \begin{Remark}
 \label{Rk:norm} {\rm (Normalization)} \\
The Christoffel symbols depend only on the ratio of the two coefficients of the  metric. In order to have the same parameter $k$ in front of the metric on $\mc{X}^J_n$ as in \cite{SB20N}, in Section 4 we will write the metric on 
  $\mc{D}^J_n$ as
  \begin{equation}
  \label{metricBall}
  \dd s^2_{\mc{D}^J_n}(W,z)=k \tr (M\dd W \bar{M}\dd\bar{W})+\nu \tr (A^t \bar{M}\bar{A}),
  \end{equation}
  which comes from the \Ka~ potential
  \begin{equation}
  \label{eq:fD}
  f_{\mc{D}^J_n}=-k \log \det (\un-W\bar{W})+\nu \big(z^+ M z + \Re(z^t\bar{W}M z)\big)
  \end{equation}
  \label{KaBall}
  The normalization in \eqref{Kp} and \eqref{K2f} is obtained by taking $k\mapsto \frac{k}{2}$ in all the formulas of Section 4.
 \end{Remark}
The pull-back of the metric \eqref{metricBall} is the two-parameter balanced metric on $\mc{X}^J_n$ \cite{SB20N}
\begin{equation}
\label{metricX}
\dd s^2_{\mc{X}^J_n}(v,u)=\frac{k}{4}\tr(y^{-1}\dd v \,y^{-1}\dd\bar{v})+\nu\tr\big[ (\dd u -p\dd v)y^{-1}(\dd\bar{u}-p\dd\bar{v})^t \big]
\end{equation}
related to the \Ka~ potential
\begin{equation}\label{eq:fX}
f_{\mc{X}^J_n}=-k\log\det\frac{v-\bar v}{2\ii}-\ii\nu\,(u-\bar u)(v-\bar v)^{-1}(u-\bar u)^t=-k\log\det y+2\nu\, n\,y^{-1}n^t .
\end{equation}
In the real coordinates appearing in \eqref{eq:real}, the two-parameter   balanced  metric  on the
Siegel--Jacobi upper half-plane $\mc{X}^J_n$  associated to the \Ka~potential is \cite{SB20N}
\begin{eqnarray}\label{METRICA}
\dd s^2_{\mc{X}^J_n}(x,y,p,q)&=&\frac{k}{4}\!\tr[(y^{-1}\dd x)^2+(y^{-1}\dd y )^2]+\nu[\dd p (xy^{-1}x\!+\!y)\dd p^{t}\\
&&+\dd q y^{-1} \dd q^{t}+2\dd p\, xy^{-1}\dd q^{t}].  \nonumber
\end{eqnarray}   

\begin{Remark} (The real metric matrix and its inverse). The metric \eqref{METRICA} is block diagonal with respect
to the splitting $(x, y) \oplus (p, q)$.
  The matrix form of the metric associated  with \eqref{METRICA} is
\begin{equation}\label{begGGm}
g_{\mc{X}^J_n}\!=\!
\!\left(\begin{array}{cccc}g_{xx} &0 &0 &0\\
0&g_{yy}&0&0\\
0&0&g_{pp} & g_{pq}\\0&0&g_{qp}&g_{qq}\\
\end{array}\right),
\begin{array}{ccc}
\quad g_{xx}\!=\!g_{yy}\!=\!\frac{k}{4}y^{-2},\\
\quad g_{pp}\!=\!\nu(xy^{-1}x+y),\\
\quad g_{pq}\!=\!\nu xy^{-1}, \quad g_{qq}\!=\nu y^{-1}.
\end{array}
\end{equation}
The inverse of the  matrix \eqref{begGGm} is
\begin{equation}\label{INV}
g^{-1}_{\mc{X}^J_n}=
\left(\begin{array}{cccc}
g^{xx} & 0 & 0 & 0\\
 0 & g^{yy} & 0 & 0 \\
 0 & 0 & g^{pp} & g^{pq}\\
 0 & 0 & g^{qp} & g^{qq}
\end{array}\right),
\end{equation}
\begin{equation}\label{INVV}
g^{xx}=g^{yy} =\frac{4}{k}y^2,\quad g^{pp}=\frac{1}{\nu} y^{-1}  , \quad
g^{pq}=-\frac{1}{\nu}y^{-1}x, \quad g^{qq}=\frac{1}{\nu}(xy^{-1}x+y).
\end{equation}
\end{Remark}
\noindent  Applying the coordinate change \eqref{eq:real}, $\mc{D}^J_n\!\ni\!
 (v,u)\!\rightarrow \!(x,y,p,q)\!\in\!\mc{X}^J_n$, to \eqref{BFR2}:
\begin{equation}\label{BUVpq}
B(v,u)=\dd u -p \dd v
\end{equation}
we find its corresponding expression in real coordinates
\begin{equation}\label{BUVpq1}
B(x,y,p,q)= \dd (pv+q)-p \dd v= v\dd p+\dd q=(x+\ii y)\dd p  +\dd q. 
\end{equation}

In the following we reproduce Comment 5.5 from \cite{SB19} with some
completions
\begin{Comment}\label{CM1}
In \cite[\S~ 36]{cal3} and  \cite[(9) \S ~ 37]{cal3},
where  $c_1=-\frac{k}{2}$, $c_2=\nu\pi$, the \Ka~ potential for $n=1$
has the form \begin{equation}\label{POT1}
  f'(\tau,z)= -\frac{k}{2}\log\frac{ \tau-\bar{\tau}}{2\ii}
  -\ii\pi\nu \frac{(z-\bar{z})^2}{\tau-\bar{\tau}}.
  \end{equation}
For $k/2\to k$, $\pi \nu \to \nu$, $(\tau,z)\to(v,u)$ we recover \eqref{eq:fX} for $n=1$. Applying the recipe
\eqref{KALP2} to \eqref{POT1} we get the \Ka~ two-form
\begin{equation}\label{LALA}
-\ii \omega_{\mc{X}^J_1}(\tau,z)=f'_{\tau\bar{\tau}}\dd
\tau\wedge\dd \bar{\tau}+f'_{\tau\bar{z}}\dd \tau\wedge\dd \bar{z}
+\bar{f'}_{\tau\bar{z}}\dd z\wedge \dd\bar{\tau} +f'_{z\bar{z}}\dd z\wedge\dd \bar{z}.
\end{equation}
where (after taking $k/2 \to k,~\pi\nu \to \nu$)
\begin{subequations}
  \begin{align*}
 &f'_{\tau}\!=\!\frac{\partial f'(\tau,z)}{\partial \tau}\!=\!-k\frac{1}{\tau-\bar{\tau}}+\ii \nu
    \frac{(z-\bar{z})^2}{(\tau-\bar{\tau})^2}, \quad
    f'_{z} \!=\!\frac{\partial f'(\tau,z)}{\partial z} =-2\ii\nu\frac{z-\bar{z}}{\tau-\bar{\tau}},\\
  &   f'_{\tau\bar{\tau}}=-k\frac{1}{(\tau-\bar{\tau})^2}+2\ii
           \nu\frac{(z-\bar{z})^2}{(\tau-\bar{\tau})^3},
 \quad f'_{\tau\bar{z}} =-2\ii
    \nu\frac{z-\bar{z}}{(\tau-\bar{\tau})^2}={\bar{f'}}_{z\bar{\tau}},  \quad f'_{z\bar{z}}=2\ii\nu\frac{1}{\tau-\bar{\tau}},
 \end{align*}
\end{subequations}
The metric {\emph{(8)}} in \cite{cal3}  differs from  the metric
 \eqref{LALA} by a factor of 2,
 since  the Hermitian metric used by  \Ka~  is
 $~\dd s^2=2g_{i\bar{j}}\dd z_i\otimes \dd\bar{z}_j$.
The same two-form was  obtained by Berndt  \cite[p. 30]{bern}, where the
 denominator of the first term in $f'_{\tau\bar{\tau}}$ was misprinted as $\tau-\bar{\tau}$. Equation
 \eqref{LALA} appears also in  \cite[p. 30]{bern} and \cite[p. 62]{bs}.
 \end{Comment}
 Taking $(\tau,z)\to(v,u)$ in \eqref{LALA} we have
 \begin{equation}
-\ii \omega_{\mc{X}^J_1}(v,u)=f_{v\bar{v}}\dd
v\wedge\dd \bar{v}+f_{v\bar{u}}\dd v\wedge\dd \bar{u}
+\bar{f}_{v\bar{u}}\dd u\wedge\dd \bar{v} +f_{u\bar{u}}\dd u\wedge\dd \bar{u}.
\end{equation}
\vspace{-1.5em}
\begin{equation}
f_{v\bar{v}}=\frac{-k}{(v-\bar{v})^2}+2\ii
           \nu\frac{(u-\bar{u})^2}{(v-\bar{v})^3},
 \quad f_{v\bar{u}} =-2\ii
    \nu\frac{u-\bar{u}}{(v-\bar{v})^2}={\bar{f}}_{u\bar{v}},  \quad f_{u\bar{u}}=\frac{2\ii\nu}{v-\bar{v}}.
\end{equation}

\begin{Remark} In \cite{SB20N} we showed that the \Ka~ two-form can be also written as
\begin{equation}{{-\ii \omega_{\mc{X}^{J}_{n}}}(v,u) =\frac{k}{2}\tr H\wedge H^{+}}+\frac{2\nu}{\ii}\tr{G^tD\wedge\bar{G}},
 \end{equation}
 with notations
 \begin{equation}
 H=D \dd v,\quad D=(\bar{v}-v)^{-1},\quad G(v,u)=\dd u^t-\dd v(v-\bar{v})^{-1}(u-\bar{u})^t
\end{equation}
and that the matrix corresponding  to the balanced  metric associated reads
 \begin{subequations}\label{kmb}
 \begin{align}
  & h_ {(v,\bar{v})}\!=\!\frac{k}{2^{3}}\tr(y^{-1}\dd v\wedge \dd v^{+}y^{-1})\!+\!4\nu\tr[(u-\bar{u})y^{-1}\dd vy^{-1}\wedge \dd v^{+}y^{-1}(u^{+}\!-\!u^{t})], \\
 &  h_{(v,\bar{u})}= -2\nu\ii\tr[(u-\bar{u})y^{-1}\dd v\wedge y^{-1}\dd v^{+} -\dd u\wedge y^{-1}(u^{+}-u^{t})],\\
 & h_{(\bar{u},v)}=h_{(v,\bar{u})}^{+},\\
 & h_{(u,\bar{u})}=-\ii \nu\tr(\dd u\wedge y^{-1}\dd u^{+}).
 \end{align}
 \end{subequations}
 
\end{Remark}

\begin{Remark}[The FC coordinates]\label{rem:FC}
In the variables $(W,\eta)$ of \eqref{eq:eta} we have the one-form $A=\dd\eta-W\dd\bar\eta$, and the Kähler two-form \eqref{K2f} becomes 
\[
-\ii\,\omega_{\mc{D}^J_s}(W,\eta)=\frac k2\tr(B\wedge\bar B)+\nu\tr\big(\dd\eta^t\wedge\dd\bar\eta\big) ,\quad with~~ B=M\dd W.
\]
 The associated Hermitian matrix is therefore block-diagonal, $$h=diag\big(\frac{k}{2}\tr(B\wedge\bar B),\nu\tr(\dd\eta^t\wedge\dd\bar\eta)\big).$$
  However, the change of variables $(W,z)\mapsto(W,\eta)$ is \emph{not} holomorphic, so the formulas for the Christoffel symbols of the Chern connection cannot be applied in the coordinates $(W,\eta)$. This is why in Section~4 we work in the holomorphic coordinates $(W,z)$ and $(v,u)$, and use $\eta$ only as an abbreviation.
\end{Remark}

\section{Invariant metric on $\tilde{\mc{X}}^J_n$}
\label{sec:inv}

With \cite[Lemma 8]{SB20N}, the action of $G^J_n(\R)$ on 
$\tilde{\mc{X}^J_n}\approx \mc{X}^J_{n}\times \R$ is
\begin{subequations}
\begin{align}
&(M,(\lambda,\mu,\kappa))\times(v',u',\kappa')\rightarrow (v_1,u_1,\kappa_1)\\
&(M,(\lambda,\mu,\kappa))\times(x',y',p',q',\kappa')\rightarrow(x_{1},y_{1},p_{1},q_{1},\kappa_{1}),
\end{align}
\end{subequations}
where $\kappa_{1}=\kappa+\kappa'+\lambda q'^{\,t}-\mu p'^{\,t}$ and
the action of $G^{J}_{n}(\R)_{0}$ on $\mc{X}^J_n$ is 
$$v_{1}=(av'+b)(cv'+d)^{-1},\quad u_1=(u'+\lambda v'+\mu)(cv'+d)^{-1}.$$
The one-form 
\begin{equation}
\lambda:=\dd \kappa -p \dd q^t + q\dd p^t
\end{equation}
is invariant under the Heisenberg translations 
$$p_1=p'+\lambda,\quad q_1=q'+\mu,\quad \kappa_1=\kappa'+\kappa+\lambda q'^{\,t}-\mu p'^{\,t},$$ and the invariant metric on $\tilde{\mc{X}}^J_n$ is
\begin{equation}
\dd s^2_{\tilde{\mc{X}}^J_n}(x,y,p,q,\kappa)=\dd s^2_{{X}^J_n}(x,y,p,q)+\delta(\dd \kappa\!-\!p\dd q^{t}\!+\!q\dd p^t )^2,\quad \delta>0,
\end{equation}
with $\dd s^2_{\mc{X}^J_n}$ given by \eqref{METRICA}.
\begin{Remark}
Since $\tilde{\mc{X}}^J_n$ is odd dimensional, it is not a \Ka~ manifold, and the \Ka~ forrmalism of the Appendix applies only to $\mc{X}^J_n$ and $\mc{D}^J_n$; the geometry of $\tilde{\mc{X}}^J_n$ as an almost cosymplectic manifold is discussed in \cite{SB22,SB20,LinHam26}.
\end{Remark}

\section{Berry connections and phases on $\mc{D}^J_n$ and $\mc{X}^J_n$}\label{sec:berry}
We recall that general formulas for the Christoffel symbols, the geodesic equations and connection matrices on the Siegel-Jacobi ball $\mc{D}^J_n$ were studied in \cite{GAB}. We remind the reader the expression for the \Ka~ two-form from loc. cit.
\begin{eqnarray}
-\ii\omega_{\mc{D}^J_{n}}(z,w) &=&h_{ij}\dd z_{i}\wedge\dd\bar{z}_{j}+
(h_{i\bar{p}\bar{q}}\dd z_{i}\wedge\dd \bar{w}_{pq}-\bar{h}_{i\bar{p}\bar{q}}\dd \bar{z}_i\wedge \dd w_{pq})+\\
&+&h_{pq\bar{m}\bar{n}}\dd w_{pq}\wedge \dd \bar{w}_{mn}\nonumber
\end{eqnarray}
and for the Hermitean matrix attached to the balanced metric
\begin{equation}
h=\left[ {\begin{array}{cc}
h_{ij} & h_{i\bar{p}\bar{q}}\\
h_{pq\bar{i}} &h_{pq\bar{m}\bar{n}}\\
\end{array} } \right],
\end{equation}
with the components
\begin{subequations}
\begin{align}
h_{ij}&=\mu\bar{M}_{ij},\qquad
f_{pq}=1-\frac{1}{2}\delta_{pq},\\
h_{i\bar{p}\bar{q}}&=\mu(\eta_{q}\bar{M}_{ip}+\eta_{p}\bar{M}_{iq})f_{pq},\qquad
h_{pq\bar{m}\bar{n}}=\frac{k}{2}h^{k}_{pq\bar{m}\bar{n}}+\mu h^{\mu}_{pq\bar{m}\bar{n}},\\
h^{k}_{pq\bar{m}\bar{n}}&=
2M_{mp}M_{nq}(\un-\delta{pq})+2M_{mq}M_{np}(\un-\delta_{mn})+M^{2}_{mp}\delta_{pq}\delta_{mn},\\
h^{\mu}_{pq\bar{m}\bar{n}}&=[\bar{\eta}_{p}(\eta_{n}\bar{M}_{qm}+\eta_{m}\bar{M}_{qn})+
\bar{\eta}_{q}(\eta_n\bar{M}_{pm}+\eta_{m}\bar{M}_{pn}]f_{pq}f_{mn}.
\end{align}
\end{subequations} 
We do not repeat here the analysis for $\mc{D}^J_n$ already given in \cite{GAB}, we only mention that the metric, \Ka~ two-form and geodesic equations remain the same when passing from $\mc{D}^J_n$ to $\mc{X}^J_n$  via the partial Cayley transform $\Phi$: $(W,z)\to(v,u)$. 

When going from $\mc{D}^J_n$ to $\mc{X}^J_n$, the Christoffel symbols and connection matrices change by an inhomogeneous term $\dd^2\Phi$, the Berry connection modifies by a gauge term, and thus the Berry phase remains the same. We try to prove these in what follows.

\begin{Proposition}\label{prop:cayley}
The partial Cayley transform \eqref{cayley1} is an isometry, $\Phi^*\dd s^2_{\mc{D}^J_n}=\dd s^2_{\mc{X}^J_n}$ (notation $\Phi^*$ means the pull-back of $\Phi$), and the Christoffel symbols satisfy the transformation law \eqref{CCC}, which in the notation of bilinear maps reads
\begin{equation}\label{eq:law}
\Gamma_{\mc{D}^J_n}\big(\dd\Phi\,X,\dd\Phi\,Y\big)=\dd\Phi\big(\Gamma_{\mc{X}^J_n}(X,Y)\big)-\dd^2\Phi(X,Y).
\end{equation}
\end{Proposition}
\noindent  More concretely, $\dd\Phi=\frac{\partial(W,z)}{\partial(v,u)}$.
\begin{proof}
Transformation $\Phi$ is holomorphic and the Kähler potentials \eqref{eq:fD} and \eqref{eq:fX} differ, after composition with $\Phi$, by the real part of a holomorphic function; the Chern connection is determined by the metric. 

For $n=1$ and $\nu=0$ one can check \eqref{eq:law} by hand. 
With the following derivatives, together with \eqref{CRISTU} and \eqref{CCC}
$$\frac{\dd v}{\dd W}\!=\!\frac{2\ii}{(1-W)^2},\quad \frac{\dd^2v}{\dd W^2}\!=\!\frac{4\ii}{(1-W)^3},\quad \frac{\dd W}{\dd v}=\frac{(1-W)^2}{2\ii},\quad \Gamma^v_{vv}=\frac{\ii}{y},\quad y=\frac{1-|W|^2}{|1-W|^2}$$
we get
\[
\Gamma^W_{WW}=\Gamma^v_{vv}\frac{\dd v}{\dd W}+\frac{\dd^2v}{\dd W^2}\frac{\dd W}{\dd v}\!=\!-\frac{2}{y(1-W)^2}+\frac{2}{1-W}=\frac{2\bar W}{1-|W|^2}.
\]

\end{proof}

\subsection{Berry connections on $\mc{D}^J_n$ and $\mc{X}^J_n$}\label{sec:BC}

By Proposition \ref{PR44} in the Appendix, the Berry connection is $A_B=-\Im\theta_L$, where $\theta_L=\partial f$ is the $(1,0)$-part of the differential of the Kähler potential $f$.

\begin{Proposition}\label{prop:berry}
a) For the \Ka~ potential \eqref{eq:fD} on $\mc{D}^J_n$, we get
\begin{eqnarray}\label{eq:thLD}
\theta_L&=&k\tr\big(\bar{W}M\,\dd W\big)+\nu\Big(\bar{\eta}^t\dd z+\frac{1}{2}\bar{\eta}^t\dd W\,\bar{\eta}\Big)\\
&=&k\tr\big(\bar{W}M\,\dd W\big)+\nu\Big(\bar{\eta}^t\dd\eta-\bar{\eta}^t W\dd\bar{\eta}-\frac{1}{2}\bar{\eta}^t\dd W\,\bar{\eta}\Big),\nonumber
\end{eqnarray}
and the Berry connection $A_B=-\Im\theta_L$.

\vspace{0.5em}

b) For the \Ka~ potential \eqref{eq:fX} on $\mc{X}^J_n$,
\begin{equation}\label{eq:thLX}
\theta_L=\frac{\ii k}{2}\tr\big(y^{-1}\dd v\big)-\ii\nu\big(2\,\dd u\,p^t-p\,\dd v\,p^t\big),
\end{equation}
and, in the real coordinates \eqref{eq:real}, the Berry connection becomes
\begin{eqnarray}\label{eq:ABX}
A_B&=&-\frac{k}{2}\tr\big(y^{-1}\dd x\big)+\nu\big(2\,\dd m\,p^t-p\,\dd x\,p^t\big)\\
&=&-\frac{k}{2}\tr\big(y^{-1}\dd x\big)+\nu\big(2\,\dd q\,p^t+\dd(p\,x\,p^t)\big).\nonumber
\end{eqnarray}
In particular, up to the exact (gauge) term $\nu\,\dd(pxp^t)$, $A_B\simeq-\frac{k}{2}\tr(y^{-1}\dd x)+2\nu\,\dd q\,p^t$.
\end{Proposition}

\begin{proof}
a) We have the relation 
$$\partial\log\det(\un-W\bar W)=-\tr(\bar{W}M\dd W)$$
and a direct computation from \eqref{MFFFF} gives 
$$\partial_z F=\bar{\eta}^t\dd z, \quad \partial_W F=\frac{1}{2}\bar{\eta}^t\dd W\bar{\eta}.$$ 
In paticular, for $n=1$: $\partial_z F=\bar{\eta}$, 
$\partial_w F=\frac{1}{2}\bar{\eta}^2$. The second form of \eqref{eq:thLD} follows from $$\dd z=\dd\eta-\dd W\bar{\eta}-W\dd\bar{\eta}.$$

\vspace{0.5em}
b) We have
$$\partial\log\det y=\frac{1}{2\ii}\tr(y^{-1}\dd v),\quad \partial n=\frac{1}{2\ii}\dd u, \quad \partial y=\frac{1}{2\ii}\dd v,$$
and hence 
$$\partial(ny^{-1}n^t)=\frac{1}{2\ii}\big(2\dd u\,p^t-p\,\dd v\,p^t\big).$$
 Taking imaginary parts, we get
 $$\Im\big(\frac{\ii k}{2}\tr(y^{-1}\dd v)\big)=\frac{k}{2}\tr(y^{-1}\dd x)$$ 
$$\Im\big(-\ii\nu(2\dd u\,p^t-p\dd v\,p^t)\big)=-\nu(2\dd m\,p^t-p\dd x\,p^t).$$ 
Finally,
 $$\dd m=\dd p\,x+p\,\dd x+\dd q, \quad \dd(pxp^t)=2\,\dd p\,x\,p^t+p\,\dd x\,p^t.$$
\end{proof}

\subsection{Berry phases on $\mc{D}^J_n$ and $\mc{X}^J_n$}\label{sec:BP}

By \eqref{BF}, the Berry phase of a closed curve $C$ is $\varphi_B(C)=\oint_CA_B$. Since the \Ka~ potential $f$ is real, $\theta_L+\bar\theta_L=\dd f$, so $\Re\theta_L=\frac{1}{2}\dd f$ is exact and
\begin{equation}\label{BP1}
\varphi_B(C)=-\Im\oint_C\theta_L .
\end{equation}
The manifolds $\mc{D}^J_n\approx\mc{D}_n\times\C^n$ and $\mc{X}^J_n\approx\mc{X}_n\times\C^n$ are contractible, hence every closed curve $C$ is the boundary of a surface $S$, and by \eqref{HOL}, \eqref{DDP3}
\begin{equation}\label{BP2}
\varphi_B(C)=\int_S\dd A_B=-\int_S\omega ,
\end{equation}
which does not depend on the choice of $S$. In this subsection we use on $\mc{D}^J_n$ the normalization \eqref{eq:fD} of the \Ka~ potential, for which Proposition \ref{prop:berry} a) was written, and on $\mc{X}^J_n$ the potential \eqref{eq:fX}; the normalization \eqref{Kp}, \eqref{K2f} is obtained with $k\mapsto\frac{k}{2}$ in the terms containing $k$.

\begin{lemma}\label{lem:omega}
a) With the normalization \eqref{eq:fD},
\begin{equation}\label{BPomD}
\omega_{\mc{D}^J_n}=\ii k\tr\big(M\dd W\wedge\bar{M}\dd\bar{W}\big)+\ii\nu\tr\big(A^t\bar{M}\wedge\bar{A}\big).
\end{equation}
b) In the real coordinates \eqref{eq:real},
\begin{equation}\label{BPomX}
\omega_{\mc{X}^J_n}(x,y,p,q)=\frac{k}{2}\tr\big(y^{-1}\dd x\wedge y^{-1}\dd y\big)-2\nu\,\dd p\wedge\dd q^t .
\end{equation}
\end{lemma}
\begin{proof}
a) follows from \eqref{KALP2} and \eqref{metricBall}. 

b) The first term of \eqref{metricX} gives $\ii\frac{k}{4}\tr(y^{-1}\dd v\wedge y^{-1}\dd\bar{v})=\frac{k}{2}\tr(y^{-1}\dd x\wedge y^{-1}\dd y)$. 

For the second term we use \eqref{BUVpq1}, $\dd u-p\dd v=\dd p\,v+\dd q$, the terms $\dd q\,y^{-1}\wedge\dd q^t$ and $\dd p\,(vy^{-1}\bar{v})\wedge\dd p^t$ vanish, because $y^{-1}$ and $vy^{-1}\bar{v}=xy^{-1}x+y$ are real symmetric, while the mixed terms give $\ii\nu\,\dd p\,(v-\bar{v})y^{-1}\wedge\dd q^t=-2\nu\,\dd p\wedge\dd q^t$.
\end{proof}

One checks directly with \eqref{eq:ABX} that $\dd A_B=-\omega_{\mc{X}^J_n}$, since $\dd\tr(y^{-1}\dd x)=\tr(y^{-1}\dd x\wedge y^{-1}\dd y)$ and $\dd(\dd q\,p^t)=\dd p\wedge\dd q^t$.

\begin{Proposition}\label{prop:BPgauge}
Under the partial Cayley transform \eqref{cayley1}:

a) the \Ka~ potentials \eqref{eq:fD} and \eqref{eq:fX} are related by
\begin{equation}\label{BPgauge}
f_{\mc{D}^J_n}\circ\Phi=f_{\mc{X}^J_n}+2\Re g,
\end{equation}
where
$$g(v,u):=k\log\det\frac{v+\ii\un}{2}+\ii\nu\,u(v+\ii\un)^{-1}u^t$$
is holomorphic on $\mc{X}^J_n$;

b) consequently
\begin{equation}\label{BPgaugeA}
\Phi^*\theta_L^{\mc{D}^J_n}=\theta_L^{\mc{X}^J_n}+\dd g,\qquad
\Phi^*A_B^{\mc{D}^J_n}=A_B^{\mc{X}^J_n}-\dd\Im g ,
\end{equation}
i.e. the Berry connections on $\mc{D}^J_n$ and $\mc{X}^J_n$ are gauge equivalent, and for every closed curve $C$ in $\mc{X}^J_n$
\begin{equation}\label{BPequal}
\varphi_B^{\mc{D}^J_n}(\Phi\circ C)=\varphi_B^{\mc{X}^J_n}(C).
\end{equation}
\end{Proposition}
\begin{proof}
a)  Since $v$ commutes with $v\pm\ii\un$, from \eqref{cayley1} we get
$$
\un-W\bar{W}=(v+\ii\un)^{-1}\,4y\,(\bar{v}-\ii\un)^{-1}.
$$
Recalling relation \eqref{eq:fD} for $f_{\mc{D}^J_n}$, we have the following: 
$$\det(\un-W\bar{W})=4^n\det y\,|\det(v+\ii\un)|^{-2}=\det y\,\Big|\det\frac{v+\ii\un}{2}\Big|^{-2},$$
$$-k\log\det(\un-W\bar{W})=-k\log\det y+2\Re\Big[k\log\det\frac{v+\ii\un}{2}\Big] .$$
For the $\nu$-part, the expressions \eqref{MMM} give
\begin{eqnarray*}
F_1+\tfrac12(F_2+F_3)&=&-\tfrac12(u-\bar{u})y^{-1}(u-\bar{u})^t+2\Re\big[\ii u(v+\ii\un)^{-1}u^t\big]\\
&=&2ny^{-1}n^t+2\Re\big[\ii u(v+\ii\un)^{-1}u^t\big].
\end{eqnarray*}

Adding the two relations and comparing with \eqref{eq:fD}, \eqref{eq:fX} gives \eqref{BPgauge}.

\vspace{0.5em}

b) Since $g$ is holomorphic, $\partial(2\Re g)=\partial(g+\bar{g})=\dd g$, and $A_B=-\Im\theta_L$ changes by $-\dd\Im g$. The function $\log\det\frac{v+\ii\un}{2}$ is single valued on the simply connected domain $\mc{X}_n$, because $\det(v+\ii\un)\neq0$ for $\Im v>0$, hence $\oint_C\dd\Im g=0$.
\end{proof}

\begin{Proposition}\label{prop:BPD}
Let $C$ be a closed curve in $\mc{D}^J_n$, bounding a surface $S$.

a) (Heisenberg loops.) If $W=W_0$ is constant along $C$, then
\begin{equation}\label{BPDa}
\varphi_B(C)=-\nu\oint_C\Im\big(\bar{\eta}^t\dd\eta\big)=-2\nu\sum_{i=1}^n\mc{A}_i(C),
\end{equation}
where $\mc{A}_i(C)$ is the oriented area (positive for the counterclockwise orientation) of the projection of the curve $\eta(C)$ on the plane $(\Re\eta_i,\Im\eta_i)$. The phase depends neither on $W_0$ nor on $k$.

b) (Siegel loops.) If $z=0$ along $C$, then
\begin{equation}\label{BPDb}
\varphi_B(C)=-k\oint_C\Im\tr\big(\bar{W}M\dd W\big)=-\ii k\int_S\tr\big(M\dd W\wedge\bar{M}\dd\bar{W}\big),
\end{equation}
which does not depend on $\nu$. For $n=1$,
\begin{equation}\label{BPDb1}
\varphi_B(C)=-2k\int_S\frac{\dd\Re w\wedge\dd\Im w}{(1-|w|^2)^2}=-\frac{k}{2}\operatorname{Area}_{\rm hyp}(S),
\end{equation}
where $\operatorname{Area}_{\rm hyp}$ is the area with respect to the metric $4|\dd w|^2/(1-|w|^2)^2$ of curvature $-1$. 
\end{Proposition}
\begin{proof}
a) For $\dd W=0$, \eqref{eq:thLD} gives $\theta_L=\nu\bar{\eta}^t\dd z$, and with $\dd z=\dd\eta-W_0\dd\bar{\eta}$,
$$\theta_L=\nu\Big(\bar{\eta}^t\dd\eta-\frac{1}{2}\dd\big(\bar{\eta}^tW_0\bar{\eta}\big)\Big),$$
because $W_0$ is symmetric and constant. 

b) For $z=0$ we have $\eta=0$, so only the first term of \eqref{eq:thLD} survives, and \eqref{BP2} with \eqref{BPomD} gives \eqref{BPDb}. For $n=1$, $\dd w\wedge\dd\bar{w}=-2\ii\,\dd\Re w\wedge\dd\Im w$. 
\end{proof}

\begin{Proposition}\label{prop:BPX}
Let $C$ be a closed curve in $\mc{X}^J_n$, bounding a surface $S$.

a) (Heisenberg loops.) If $x,y$ are constant along $C$, then
\begin{equation}\label{BPXa}
\varphi_B(C)=2\nu\oint_C\dd q\,p^t=\nu\oint_C\big(p\,\dd q^t-q\,\dd p^t\big)=-2\nu\sum_{i=1}^n\mc{A}_i(C),
\end{equation}
where $\mc{A}_i(C)$ is the oriented area of the projection of $C$ on the plane $(q_i,p_i)$. The phase depends neither on $v=x+\ii y$ nor on $k$. For the circle $(q_1,p_1)=(q^0_1+r\cos t,\,p^0_1+r\sin t)$, with the other coordinates fixed, $\varphi_B=-2\pi\nu r^2$.

b) (Siegel loops.) If $p,q$ are constant along $C$, then
\begin{equation}\label{BPXb}
\varphi_B(C)=-\frac{k}{2}\oint_C\tr\big(y^{-1}\dd x\big)=-\frac{k}{2}\int_S\tr\big(y^{-1}\dd x\wedge y^{-1}\dd y\big),
\end{equation}
which does not depend on $\nu$. For $n=1$, $\varphi_B(C)=-\frac{k}{2}\operatorname{Area}_{\rm hyp}(S)$, where $\operatorname{Area}_{\rm hyp}$ is the area with respect to $(\dd x^2+\dd y^2)/y^2$.

c) (General loops.) For an arbitrary closed curve $C=\partial S$,
\begin{equation}\label{BPXgen}
\varphi_B(C)=-\frac{k}{2}\int_S\tr\big(y^{-1}\dd x\wedge y^{-1}\dd y\big)+2\nu\int_S\dd p\wedge\dd q^t .
\end{equation}
\end{Proposition}
\begin{proof}
a) For constant $x,y$, in \eqref{eq:ABX} the term $\tr(y^{-1}\dd x)$ vanishes and $\nu\dd(pxp^t)$ is exact, so only $2\nu\,\dd q\,p^t$ contributes. Moreover $2\dd q\,p^t=(p\,\dd q^t-q\,\dd p^t)+\dd(qp^t)$, and by Green's formula $\oint p_i\dd q_i=-\mc{A}_i(C)$.

b) For constant $p,q$ the $\nu$-terms of \eqref{eq:ABX} reduce to $\nu\,p\,\dd x\,p^t=\dd(\nu\,pxp^t)$, which is exact. Then apply Stokes' formula and $\dd\tr(y^{-1}\dd x)=\tr(y^{-1}\dd x\wedge y^{-1}\dd y)$. 

c) follows from \eqref{BP2} and \eqref{BPomX}.
\end{proof}

\begin{Remark}[Berry phase and $\tilde{\mc{X}}^J_n$]\label{rem:BPext}
Since $\tilde{\mc{X}}^J_n$ is odd dimensional, Proposition \ref{PR44} does not define a Berry connection on it. However, the extra coordinate $\kappa$ parametrizes the center of the Heisenberg group, which acts on the coherent states only by a phase, so $\tilde{\mc{X}}^J_n\rightarrow\mc{X}^J_n$ plays the role of the bundle of phases over $\mc{X}^J_n$. By \eqref{eq:ABX}, up to an exact form,
$$A_B\simeq-\frac{k}{2}\tr\big(y^{-1}\dd x\big)+\nu\big(p\,\dd q^t-q\,\dd p^t\big)=-\frac{k}{2}\tr\big(y^{-1}\dd x\big)+\nu\big(\dd\kappa-\lambda\big),$$
where $\lambda=\dd\kappa-p\,\dd q^t+q\,\dd p^t$ is the invariant one-form on $\tilde{\mc{X}}^J_n$ of Section \ref{sec:inv}. Hence, if a closed curve $C$ in $\mc{X}^J_n$ is lifted to a curve $\tilde{C}$ in $\tilde{\mc{X}}^J_n$ along which $\lambda=0$, the lift is in general not closed, and
$$\varphi_B(C)=-\frac{k}{2}\oint_C\tr\big(y^{-1}\dd x\big)+\nu\,\Delta\kappa(\tilde{C}),\qquad \Delta\kappa(\tilde{C})=\kappa(\tilde{C}(1))-\kappa(\tilde{C}(0)).$$
For a Heisenberg loop ($x,y$ constant) we get $\Delta\kappa(\tilde{C})=\oint_C(p\,\dd q^t-q\,\dd p^t)=-2\sum_{i=1}^n\mc{A}_i(C)$, and we recover \eqref{BPXa}. Thus the Heisenberg part of the Berry phase is recorded by including the coordinate $\kappa$ of $\tilde{\mc{X}}^J_n$, while the Siegel part $-\frac{k}{2}\tr(y^{-1}\dd x)$ is not seen by $\kappa$.
\end{Remark}

\section{Appendix}

 \subsection{Balanced metric on homogeneous \Ka~ manifolds}

The starting point in  Perelomov's approach to coherent states (CS) is  the triplet
$(G,\pi,\got{H})$, where $\pi$ is a unitary, irreducible representation
of the Lie
group $G$ on a separable complex  Hilbert space $\got{H}$  \cite{perG}. We also recall the work on coherent states performed in \cite{BER7,SBS} .

Two types of CS-vectors belonging to  $\got{H}$ are locally defined on
$M=G/H$:  the normalized (respectively un-normalized) CS-vector
 $\underline{e}_x$ (respectively, $e_z$) \cite[\S 6, Remark 4, (6.25)]{SB95}
 \begin{equation}\label{2.1}
\underline{e}_x=\exp(\sum_{\phi\in\Delta^+}x_{\phi}{\mb{X}}^+_{\phi}-{\bar{x}}_{\phi}{\mb{X}}^-_{\phi})e_0,
\quad e_z=\exp(\sum_{\phi\in\Delta^+}z_{\phi}{\mb{X}}^+_{\phi})e_0,
\end{equation}
where $e_0$ is the extremal weight vector of the representation $\pi$,
$\Delta^+$ is the set of positive roots
of the Lie algebra $\got{g}$, and   $X_{\phi}$, $\phi\in\Delta$, and
$X^+_{\phi}$   ($X^-_{\phi}$)
 are the positive (respectively, negative) generators.

In the standard procedure of CS,
the  $G$-invariant \Ka~ two-form  on a $2n$-dimensional homogeneous
manifold $M=G/H$ is obtained from the \Ka~ potential $f$ via the recipe
\begin{subequations}\label{KALP}
  \begin{align}-\ii\omega_M & =\pa\bar{\pa}f, \quad f(z,\bar{z})=\log  K(z,\bar{z}), \quad K(z,\bar{z}):=(e_{{z}},e_{{z}}), \label{KALP1}\\
\omega_M(z,\bar{z}) & =\ii \sum_{\alpha,\beta}h_{\alpha\bar{\beta}}\dd
  z_{\alpha}\wedge \dd \bar{z}_{\beta},~
  h_{\alpha\bar{\beta}}=\frac{\pa^2 f}{\pa z_{\alpha}\pa
      \bar{z}_{\beta}},~
                      h_{\alpha\bar{\beta}}=\bar{h}_{\beta\bar{\alpha}},~\alpha,\beta=1,\dots,n,\label{KALP2}
  \end{align}
  \end{subequations}
where   $K(z,\bar{z})$
is  the scalar product of two  un-normalized Perelomov's  CS-vectors $e_{{z}}$ at
$z\in M$  \cite{sbj, perG, SB15, BER77}.

It is well known (see \cite[Theorem
4.17]{ball}, \cite[Proposition 20]{SB19}, \cite[(6), p.156]{kn}) that the condition \begin{equation}\label{condH}\dd \omega=0\end{equation} for a Hermitian
manifold to be \Ka~ is equivalent to
\begin{equation}\label{EQK}
  \frac{\pa h_{\alpha\bar{\beta}}}{\pa z_{\gamma}}= \frac{\pa
      h_{\gamma\bar{\beta}}}{\pa z_{\alpha}}, \quad\text{or}\quad \frac{\pa h_{\alpha\bar{\beta}}}{\pa z_{\gamma}}= \frac{\pa
      h_{\alpha\bar{\gamma}}}{\pa z_{\bar{\beta}}},\quad\alpha,\beta,\gamma =1,\dots,n.
 \end{equation}
The Riemannian metric associated with the Hermitian  metric \cite[p.42]{ball}, \cite[p.28]{green},
   \cite[Appendix B]{SB19} is
    \begin{equation}\label{asm}\dd
    s^2_{M}(z,\bar{z})=\sum_{\alpha,\beta}h_{\alpha\bar{\beta}}\dd
    z_{\alpha}\otimes\dd \bar{z}_{\beta}.\end{equation}
  Sometimes \cite[(7.4)]{CH67} the \Ka~ two-form associated with metric \eqref{asm} is taken as follows, instead of \eqref{KALP2}:
\begin{equation}\label{KALP3}
    -\ii\omega_M=\frac{\ii}{2} \sum_{\alpha,\beta}h_{\alpha\bar{\beta}}\dd
  z_{\alpha}\wedge \dd \bar{z}_{\beta}~, \quad h_{\alpha\bar{\beta}}=\frac{\pa^2 f}{\pa z_{\alpha}\pa
      \bar{z}_{\beta}}.
 \end{equation}

The choice of $f$ in \eqref{KALP3} corresponds to the situation where the so-called $\epsilon$-function  \cite{cahII, raw,Cah} 
\begin{gather*}
\epsilon(z) := \e^{-f(z)}K_M(z,\bar{z})
\end{gather*}
is constant.
The corresponding $G$-invariant metric is called {\it balanced metric}. This denomination was first used in~\cite{don} for compact manifolds, then in \cite{arr} for non-compact manifolds, also in the context of Berezin quantization on homogeneous bounded domains. We used it also for the partially bounded domain $\mc{D}^J_n$ -- the Siegel--Jacobi ball~\cite{SB15}.

\subsection{Christoffel symbols, geodesic equations and connection matrices}

We refer to \cite{ccl,kn} and recall only some formulas used in the main text.

On a homogeneous space $M$ of dimension $n$, if we consider the hermiticity condition \eqref{EQK} in \eqref{KALP2}  and the K\"ahlerian restrictions 
\eqref{condH},  the Christoffel symbols of the Chern connection \cite[\S 3.2]{ball} are determined by \cite[(12), p. 156]{kn}
 \begin{equation}\label{CRISTU} \Gamma^{\gamma}_{\alpha\beta}=\bar{h}^{\gamma\bar{\epsilon}}\frac{\pa
  h_{\beta\bar{\epsilon}}}{\pa z^{\alpha}}=
h^{\epsilon\bar{\gamma}}\frac{\pa h_{\beta\bar{\epsilon}}}{\pa  z^{\alpha}},\quad
\text{where~ ~ ~ }
h_{\alpha\bar{\epsilon}}h^{\epsilon \bar{\beta}}=\delta_{\alpha\beta}, ~~\quad~~\alpha, \beta, \gamma,
\epsilon =1,\dots,n.
 \end{equation}
 Choose any coordinate system $(U,z^\alpha)$ of the n-dimensional affine connection 
space $M$. The transformation formula for the Christoffel coefficients under 
a change of coordinates $z^\alpha\to u^i$, where $\alpha,i=1,\dots,n$, 
 is given by (see \cite[(2.5), p.114]{ccl}, \cite[(2), p.27]{helg})
 \begin{equation}  \label{CCC}
 {\Gamma}^{k}_{ij}(u) =\Gamma^\gamma_{\alpha\beta}(z)\frac{\pa u^k}{\pa  z^\gamma}\frac{\pa z^\alpha}{\pa u^i}\frac{\pa z^\beta}{\pa u^j}
   +\frac{\pa^2z^\alpha}{\pa u^i\pa z^j}
   \frac{\pa u^k}{\pa z^\alpha},\quad i,j,k,\alpha,\beta,\gamma = 1,\ldots,n.
        \end{equation}
The geodesic equations are  \cite[(2.20), p.116]{ccl}
\begin{equation}\label{geo}
\frac{\dd^2 u^i}{\dd t^2}+\Gamma^i_{jk}\frac{\dd u^j}{\dd t}\frac{\dd u^k}{\dd t}=0.
\end{equation}
The elements of the connection matrix $\theta (z^\alpha)$ are given by \cite[p.114]{ccl} 
\begin{equation}\label{CM}
\theta_\alpha^\beta(z^\gamma)=\Gamma^\beta_{\alpha\gamma} \dd z^\gamma
\end{equation}
and under the change of coordinates $z^\alpha\to u^i$ \cite[(2.4), p.113]{ccl} we have
\begin{equation}\label{CCM}
 {\theta}^j_i(u)=\dd \left(\frac{\pa z^\alpha}{\pa u^i}\right)
 \frac{\pa u^j}{\pa z^\alpha}+\frac{\pa z^\alpha}{\pa u^i}\frac{\pa u^j}{\pa z^\beta}\theta^\beta_\alpha(z).\\
\end{equation}

\subsection{Berry phases on homogeneous \Ka~ manifolds}

\begin{Proposition}\label{PR44}
  Let $H$ be the Hamiltonian of a quantum system
  $(\Psi, \got{H}, (,))$ on the homogeneous
manifold $M=G/H$ governed by the Schr\"odinger equation
\[
  H\Psi= \ii \dot{\Psi}.
\]
Introducing notation
\begin{equation}\label{PPSI}
\Psi =e^{\ii \varphi}\tilde{e}_z, \quad \varphi\in [0,2\pi),
\end{equation}
the phase   $\varphi$ is the sum \cite{swA}
\[
  \varphi= \varphi_D+\varphi_B\]
of the dynamical phase $\varphi_D$ and the non-adiabatic Berry phase
    $\varphi_B$, where
    \[
      \varphi_D=-\int  {\mathcal  H}(t) \dd t,
    \]
     and ${\mathcal H}$ is the energy function attached to the Hamiltonian $H$
     \begin{equation}\label{ENN}
       {\mathcal H} =(\tilde{e}_z |H| \tilde{e}_z).\end{equation}

          The Berry phase is the closed integral of the  one-form $A_B$,
          called  Berry connection:
    \begin{equation}\label{BF}
      \varphi_B = \oint A_B,
    \end{equation}
    \begin{eqnarray}&&A_B \!=\!\frac{\ii}{2}\sum_{\alpha}
      (\dd z_{\alpha}\pa_{\alpha}\!-\!\dd {\bar{z}_{\alpha}}\bar{\pa}_{\alpha})\log
      (e_z,e_z)
      \!=\!-\Im \theta_L,\label{BCON}\\
      && \theta_L:=\! \sum_{\alpha}\pa_\alpha f(z,\bar{z}) \dd {z}_{\alpha}\!=\sum_{\alpha}\!\pa_{\alpha}\log(e_z,e_z) \dd z_{\alpha} \!=\!
      \sum_{\alpha}\frac{\pa_{\alpha}(e_z,e_z)}{(e_z,e_z)}\dd z_{\alpha},
      \end{eqnarray}
where $f$ is the \Ka~ potential defined in \eqref{KALP1}. Note that $\theta_L$ is the connection form of the line bundle $L$ and should not be confused with the connection matrix $\theta$ of \eqref{CM}.

 The Berry phase depends on the path and not on the Hamiltonian.
 Closed paths in $M$ imply line integrals over connection on the closed paths and are obtained through horizontal lift.
 If the motion is done on a closed path in M, it generates the fiber holonomy 
\begin{equation}\label{HOL}
\phi_B= \oint A_B=\int_S \dd A_B,
\end{equation}
where $\dd A_B$ is the curvature of the fiber bundle, a realisation of
Simon's two-form  \cite{BS}:
\begin{equation}\label{DDP3}
  \begin{split}
  \dd A_B& =\frac{\ii}{2}\sum_{\alpha,\beta} (-\frac{\pa^2f}{\pa {z}_{\beta}\pa
    \bar{z}_{\alpha}}\dd z_{\beta}\wedge\dd \bar{z}_{\alpha}
  +\frac{\pa^2 f}{\pa\bar{z}_{\beta}\pa z_{\alpha}}\dd
  \bar{z}_{\beta}\wedge \dd z_{\alpha})\\ &=
  -\ii \sum_{\alpha,\beta}\frac{\pa^2\log
    (e_z,e_z)}{\pa z_{\alpha}\pa \bar{z}_{\beta}}\dd z_{\alpha}\wedge
  \dd \bar{z}_{\beta}=-\omega_M(z,\bar{z}).
\end{split}
\end{equation}

  \begin{proof}
    The Proposition is taken from \cite[(4.17)]{sbcag},
        \cite[Proposition]{sbl}, \cite[Proposition 4.1]{FC}, see also \cite[(15)]{GO}.
The expresion \eqref{BF} of the Berry phase corresponds to the
        parallel transport, i.e. the vector
        \begin{equation}\label{PSIBAR}
          |\underline{Z})=e^{\ii \varphi_B}\tilde{e}_z, \quad
\tilde{e}_z:=(e_z,e_z)^{-\frac{1}{2}}e_z
        \end{equation}
in \eqref{PPSI} has the property  that
 $(\underline{Z},\dot{\underline{Z}}) =0$
\cite[p. 2365]{sbl}. Also, one uses relation:
\begin{equation}\label{SUMP}
  \dot e_z=\sum_{\alpha}\frac{\pa e_z}{\pa
    z_{\alpha}}\dot  z_{\alpha} \quad ,\quad \dd e_{z}=
  \sum_{\alpha}\frac{\pa e_z}{\pa z_{\alpha}}\dd z_{\alpha}.
\end{equation}
The proof of expression \eqref{DDP3}
is a consequence of the relation
\[
  f= \sum_{j=1}^nf_j\dd x_j\Longrightarrow \dd f= \sum_{j=1}^n\sum_{i=1}^n
  \frac{\pa f_j}{\pa x_i}\dd x_i\wedge\dd x_j,
\]
where $f$ is a smooth  function of $x_1,\dots,x_n$.
\end{proof}

\begin{Remark}\label{RRR}
  Equation \eqref{BCON} of $A_B$  can be written with formula \eqref{SUMP}
  as
  \begin{equation}\label{ruc}
    A_B=-\Im\frac{(e_z|\pa|e_z)}{(e_z,e_z)}.
    \end{equation}
    Equation  \eqref{ruc} is exactly \cite[(16) page 10]{swA} or \cite[(2.56)]{CH}
    \begin{equation}
A^{(n)}=- \Im\frac{<n|\pa|n>}{<n|n>}, \quad <n|n>=1.
   \end{equation}
Equation \eqref{DDP3} of $\dd\! A_B$ can be written as
    \[
      \dd A^{(n)} =-\Im \frac{(\pa e_z|\wedge|\pa e_z)}{(e_z,e_z)}.
      \]
Equation \eqref{DDP3} of $\dd A^{(n)}$ can be written as  \cite[(13) page
  10]{swA} or  \cite[(2.62), (2.63)]{CH}
\begin{equation}
  \begin{split}
    \mc{F}^{(n)}& =\dd A^{(n)}=-\Im\frac{<\dd n|\wedge|\dd n>}{<n|n>}
      =\frac{1}{2}\frac{\mc{F}^{(n)}_{ij}}{<n|n>}\dd
x_i\wedge \dd x_j\\ &=
-\Im (\frac{<\pa_i n|\pa_j n>-<\pa _jn|\pa_i n>}{<n|n>}) \dd x_i\wedge \dd x_j, <n|n>=1.
\end{split}
\end{equation}
\end{Remark}
\end{Proposition}

\subsection*{Acknowledgements}
E.M.B. acknowledges reciving financial support from the Romanian Ministry of Education
and Research through the Project PN 23 21 01 01/2023.

\end{document}